\documentclass[a4paper]{panle}
\usepackage{url}
\usepackage{cite}
\usepackage{wrapfig}
\usepackage{graphicx}
\usepackage{amsmath, amssymb, amsthm, amsfonts}
\usepackage{longtable}
\usepackage{rotating}
\usepackage{lscape}
\usepackage{epsfig}
\usepackage{multirow}
\usepackage{bm}
\usepackage{mathptmx}
\usepackage{stmaryrd} 

\newtheorem{theorem}{Theorem}
\newtheorem{corollary}{Corollary}

\usepackage{lineno}

\originalTeX
\begin{document}


\title{\bf The a priori $\mathop{\rm \bf tan}\Theta$ Theorem and Other
Estimates in the Subspace Perturbation Theory}
\maketitle
\authors{\fbox{Artur V.~Baranov}\,$^{a,}$\footnote{Deceased},
Alexander K.~Motovilov\,$^{a,b,}$\footnote{E-mail:
motovilv@theor.jinr.ru}} \setcounter{footnote}{0}
 \from{$^{a}$\,Dubna State University, Dubna, Russia}
\from{$^{b}$\,Bogoliubov Laboratory of Theoretical Physics, JINR,
Dubna, Russia}


\begin{abstract}
The latest known sharp norm estimate in the subspace perturbation
theory called the a priori $\tan\Theta$ theorem serves for the case
where the unperturbed spectral set a self-adjoint operator lies in a
finite gap of the remainder of the spectrum. Unlike the previous
trigonometric estimates (in particular, the celebrated Davis-Kahan
trigonometric theorems) that were proven to hold for any symmetric
norm, by now the a priori $\tan\Theta$ theorem was only established
for the standard operator norm. In the present research, we prove
estimates for the operators $\tan\Theta$ and $(\tan\Theta)^2$ that
already involve their symmetric norms.
\end{abstract}
\vspace*{6pt}


\section*{INTRODUCTION}
\label{sec:intro}

Let $A$ be a self-adjoint operator on a separable Hilbert space
$\mathfrak{H}$. Assume that $\sigma$ is an isolated subset of the spectrum
$\mathop{\rm spec}(A)$ of $A$, i.e.
\begin{equation}
\label{dist}
d:=\mathop{\rm dist}(\sigma,\Sigma)>0,
\end{equation}
where
$\Sigma=\mathop{\rm spec}(A)\setminus\sigma$ is the remainder of $\mathop{\rm spec}(A)$. Let
$\mathfrak{P}$ be the spectral subspace of $A$ associated with
its spectral subset $\sigma$, that is, this subspace is the range
$\mathfrak{P}=\mathop{\rm Ran} P$ of the corresponding spectral projection
$P=\mathsf{E}_A(\sigma)$ of $A$. Main task of the subspace perturbation
theory (see, e.g., \cite{Kato:1980,DK70,MotSel2006}) is to tell as much as possible
on the variation of the spectral subspace $\mathfrak{P}$ under (an additive)
bounded self-adjoint perturbation $V$, at least, until the results $\omega$
and $\Omega$ of the corresponding variation of the spectral sets
$\sigma$ and $\Sigma$ remain isolated from each there, that is,
while
$\delta:=\mathop{\rm dist}(\omega,\Omega)>0$.

There are several celebrated sharp norm estimates on the variation of
spectral subspaces known as Davis-Kahan trigonometric theorems
\cite{DK70}. The Davis-Kahan estimates involve the above distances
$d$, $\delta$ or the distance between one unperturbed and one
perturbed spectral set. The second ingredient in every of these
estimates is the quantity called the operator angle between
two subspaces. Assuming that $Q=\mathsf{E}_L(\omega)$ is the spectral
projection of the perturbed operator $L=A+V$ associated with the
spectral set $\omega$, the operator angle
$\Theta(\mathfrak{P},\mathfrak{Q})$ between the unperturbed and
perturbed spectral subspaces $\mathfrak{P}=\mathop{\rm
Ran}\mathsf{E}_A(\sigma)$ and $\mathfrak{Q}=\mathop{\rm
Ran}\mathsf{E}_L(\omega)$, respectively, is
defined by the equality (see \cite{DK70}; cf. \cite{Seelmann:2014})
\begin{equation}
\label{Theta}
\Theta:=\arcsin|P-Q|,
\end{equation}
where $|T|$ stands for the modulus of a bounded operator $T$,
$|T|=\sqrt{T^*T}$. If $V$ belongs to a symmetrically normed ideal in
the Banach algebra $\mathcal{B}(\mathfrak{H})$ of linear bounded operators on $\mathfrak{H}$,
a Davis-Kahan trigonometric estimate \cite{DK70} presents a sharp
bound for the associated symmetric norm
$\interleave\cdot\interleave$ of a trigonometric function of
$\Theta$ through the same symmetric norm of $V$. But this does not
concern a much later a priori sharp estimate on the operator angle
$\Theta$ proven in \cite{MotSel2006,AM-Tan:2012,Mot:2016} and called
the a priori $\tan\Theta$ theorem. The estimate
\begin{equation}
\label{tanT}
\|\tan\Theta\|\leq \frac{\|V\|}{d} \qquad  \text{(for $\|V\|<\sqrt{2}d$)}
\end{equation}
of this theorem serves for the case where the unperturbed spectral
set $\sigma$ lies in a finite gap of the complementary spectral set $\Sigma$ and
the perturbation $V$ is off-diagonal with respect to the spectral
set $\sigma$ in the sense that  $PVP^\perp=0$ with $P^\perp=I-P$
where $I$ is the identity operator on $\mathfrak{H}$. By now, the sharp bound
\eqref{tanT} has only been proven for the standard operator norm in
$\mathcal{B}(\mathfrak{H})$. The question on whether it holds for arbitrary unitary
invariant norms remains open.

In the present work we establish the whole series of estimates
for symmetric norms of $\tan\Theta$ (or $(\tan\Theta)^2$)
through the same symmetric norms of $V$ (or $V^2$).

When talking on a symmetrically normed ideal in $\mathcal{B}(\mathfrak{H})$ we adopt
the standard conventions and definitions that may be found, e.g., in
\cite[Section 1]{BhatiaDM:1983} or \cite[Section 4]{Seelmann:2014}.

\label{sec:preparation}
\section{RESULTS}

We open the section with a result that holds for generic mutual
position of the complementary isolated spectral sets $\sigma$ and
$\Sigma$ of the unperturbed operator $A$ under the only constraint
\eqref{dist}. Furthermore, it does not require that $\mathfrak{Q}$ is a
spectral subspace of the perturbed operator $L=A+V$.

\begin{theorem}
\label{ThTan1} Let $\mathfrak{S}$ be a symmetrically normed operator ideal in
$\mathcal{B}(\mathfrak{H})$ with the norm $\interleave{\cdot}\interleave$ and let $\mathfrak{S}$ not match
element-wise the set $\mathfrak{S}_\infty$ of all compact operators on $\mathfrak{H}$.
Assume that $\sigma$ is a spectral subset of a self-adjoint operator
$A$ in $\mathfrak{H}$ satisfying \eqref{dist} and that a self-adjoint perturbation
$V\in\mathcal{B}(\mathfrak{H})$ is off-diagonal with respect to the spectral set
$\sigma$. Also suppose that $\mathfrak{Q}$ is a reducing subspace of the
perturbed operator $L=A+V$, $\mathop{\rm Dom}(L)=\mathop{\rm Dom}(A)$, such that the
operator angle $\Theta$ between $\mathfrak{P}=\mathop{\rm
Ran}\mathsf{E}_A(\sigma)$ and $\mathfrak{Q}$ satisfies the bound
$\|\Theta\|<\frac{\pi}{2}$ (which means, in particular, that
$\|\tan\Theta\|<\infty$). If $V$ belongs to $\mathfrak{S}$ then also
$\tan\Theta\in\mathfrak{S}$. Moreover, there is a constant $c\leq
\frac{\pi}{2}$ (independent of $\mathfrak{S}$) such that
\begin{equation}\label{theorem_I}
\interleave{\tan\Theta}\interleave \leq c \left(1 + \|\tan\Theta\|^2\right)\frac{\interleave{V}\interleave}{d}.
\end{equation}
\end{theorem}

If the sets $\sigma$ and $\Sigma$ are separated from each other just
by one or two gaps, one obtains a stronger bound for
$\interleave{\tan\Theta}\interleave$.

\begin{theorem}
\label{ThTan2} Assume the hypothesis of Theorem \ref{ThTan1}.
Assume, in addition, that the spectral set $\sigma$ lies in a finite
or infinite gap of the complementary spectral set $\Sigma$, that is,
$\mathop{\rm conv}(\sigma)\cap\Sigma=\varnothing$. Then the inequality
\eqref{theorem_I} is satisfied with $c=1$.
\end{theorem}

Proofs of both Theorems \ref{ThTan1} and \ref{ThTan2} are based on
employing the graph representation of the reducing subspace $\mathfrak{Q}$
with respect to the subspace $\mathfrak{P}$ (see, e.g., \cite{KMM:2003}), the
corresponding operator Riccati equation, and known symmetric-norm
bounds on the solution to a Sylvester equation (see, e.g.
\cite{BhatiaDM:1983,Seelmann:2014} and references therein).

By using the norm bound  \eqref{tanT}, from the a priori $\tan\Theta$
theorem of Ref. \cite{MotSel2006,AM-Tan:2012} one easily derives the
following corollary to Theorem \ref{ThTan2}.

\begin{corollary}
\label{CorTan} Assume that $\mathop{\rm conv}(\sigma)\cap\Sigma=\varnothing$.
Then there is a universal constant $c_2$, $1\leq c_2\leq 3$, such
that for any off-diagonal self-adjoint perturbation $V$ satisfying the bound
$\|V\|<\sqrt{2}d$ and for any symmetric norm $\interleave{\cdot}\interleave$ the
following inequality holds:
\begin{equation}
\label{tanT3}
\interleave{\tan\Theta}\interleave\leq c_2 \frac{\interleave{V}\interleave}{d},
\end{equation}
where $\Theta$ stands for the operator angle between unperturbed and
perturbed spectral subspaces $\mathop{\rm Ran}\mathsf{E}_A(\sigma)$ and
$\mathop{\rm Ran}\mathsf{E}_L(\omega)$, respectively. Furthermore,
\begin{equation}
\label{tanT32}
\interleave{\tan\Theta}\interleave\leq 2 \frac{\interleave{V}\interleave}{d}, \quad\text{whenever}\quad\|V\|\leq d.
\end{equation}
\end{corollary}
Within the approach of \cite{Mot:2016} allowing one to obtain estimates
for singular values of $\tan\Theta$ provided that  $\|V\|<d$, one may
derive an alternative bound not for $\interleave{\tan\Theta}\interleave$ itself but
for $\interleave{(\tan\Theta)^2}\interleave$, at least in the case where the off-diagonal
perturbation $V$ is compact.%
\begin{theorem}
\label{ThLast} Assume that $\mathop{\rm conv}(\sigma)\cap\Sigma=\varnothing$ and
that the off-diagonal perturbation $V$ is compact, that is,
$V\in\mathfrak{S}_\infty$. If $\|V\|<d$ and $V^2$ belongs to a symmetrically
normed ideal $\mathfrak{S}\subset\mathfrak{S}_\infty$ with the norm $\interleave{\cdot}\interleave$
then also $(\tan\Theta)^2\in\mathfrak{S}$ where $\Theta$ is the operator
angle between the respective unperturbed and perturbed spectral
subspaces $\mathop{\rm Ran}\mathsf{E}_A(\sigma)$ and $\mathop{\rm Ran}\mathsf{E}_L(\omega)$. Moreover, the
following inequality holds:
$$
\interleave{(\tan\Theta)^2}\interleave\leq 2 \frac{\interleave{V^2}\interleave}{d^2},
\quad\text{whenever}\quad\|V\|<d\text{\, and \, } {\interleave{V^2}\interleave<\infty}.
$$
\end{theorem}
By using the language of singular numbers, from Theorem \ref{ThLast} one derives
the last result we want to mention.
\begin{corollary}
\label{CorSp}
Let $p\geq 2$. If $\mathfrak{S}=\mathfrak{S}_p$ is a $p$th Schatten class of compact
operators with the norm {$\interleave{ \cdot }\interleave_{\mathfrak{S}_p}$}, the inclusion $V\in\mathfrak{S}$
yields
$$
{\interleave{\tan\Theta}\interleave_{\mathfrak{S}_p} \leq \sqrt{2}\,\,\frac{\interleave{V}\interleave_{\mathfrak{S}_p}}{d}},
\,\quad\text{provided that}\quad\|V\|<d\text{ \,and \,} {\interleave{V}\interleave_{\mathfrak{S}_p}<\infty}.
$$
\end{corollary}
Clearly, in the case of a perturbation $V\in\mathfrak{S}_p$ with $p\geq 2$, Corollary
\ref{CorSp}, gives a bound for  $\tan\Theta$ that is essentially
tighter than the more universal bound \eqref{tanT32}.
\newpage

\section*{CONCLUSIONS}

In this work we have established several advanced bounds on the
operator angle $\Theta$ between unperturbed and perturbed spectral
subspace of a self-adjoint operator subject to an off-diagonal
perturbation chosen from a symmetrically normed ideal. These bounds
involve the function $\tan\Theta$ and are given in terms of the
respective symmetric norms. The bounds obtained complement the
standard-operator-norm bound \eqref{tanT} from the a priori
$\tan\Theta$ Theorem. The question on the sharp value of the
constant $c_2$ in the universal bound \eqref{tanT3} we have just
proven in Corollary \ref{CorTan} for $\|V\|<\sqrt{2}d$, remains open.

\section*{CONFLICT OF INTEREST}

The second author (A.K.M.) declares that there is no conflict of interest.

\bigskip

\bibliographystyle{pepan}
\bibliography{B11_biblio}

\end{document}